\documentclass[preprint,12pt,number]{elsarticle}

\usepackage{amsmath,amssymb,amsthm}
\usepackage[T1]{fontenc}
\usepackage{array}

\newtheorem{theorem}{Theorem}
\newtheorem{proposition}[theorem]{Proposition}
\newtheorem{lemma}[theorem]{Lemma}
\newtheorem{corollary}[theorem]{Corollary}

\newcommand{\doi}[1]{\texttt{doi:#1}}
\providecommand{\texorpdfstring}[2]{#1}

\newcommand{\PG}{\mathrm{PG}}
\newcommand{\PGL}{\mathrm{PGL}}
\newcommand{\PSL}{\mathrm{PSL}}
\newcommand{\PSigL}{\mathrm{P}\Sigma\mathrm{L}}
\newcommand{\PGamL}{\mathrm{P}\Gamma\mathrm{L}}
\newcommand{\GL}{\mathrm{GL}}
\newcommand{\SL}{\mathrm{SL}}
\newcommand{\Om}{\Omega}
\newcommand{\BB}{\mathcal{B}}
\newcommand{\DD}{\mathcal{D}}
\newcommand{\FF}{\mathbb{F}}

\journal{Journal of Combinatorial Theory, Series A}

\begin{document}

\begin{frontmatter}

\title{On quadruple systems with index $\lambda$ (II)}

\author[gdufe]{Zhilin Zhang\corref{cor1}}
\ead{20241032@gdufe.edu.cn}
\cortext[cor1]{Corresponding author.}
\affiliation[gdufe]{organization={\,School of Statistics and Data Science, Guangdong University of Finance and Economics},cp={},city={Guangzhou},postcode={510320},country={China}}

\author[gdei]{Delu Tian}
\ead{tiandelu@gdei.edu.cn}
\affiliation[gdei]{organization={\,School of Mathematics, Guangdong University of Education},cp={},city={Guangzhou},postcode={510303},country={China}}

\author[scut]{Shenglin Zhou}
\ead{slzhou@scut.edu.cn}
\affiliation[scut]{organization={\,School of Mathematics, South China University of Technology},cp={},city={Guangzhou},postcode={510640},country={China}}
\begin{abstract}
In this paper, we determine the simple $3$-$(v,4,\lambda)$ designs on the points of
$\PG_{n-1}(q)$ that admit a prescribed group
$\PSL_n(q)\le G\le\PGamL_n(q)$.
For $n\ge3$, a proof of Luc Teirlinck shows that only the complete
design occurs.
\end{abstract}

\end{frontmatter}
\section{Introduction}

A \emph{quadruple system} of index $\lambda$ is a $3$-$(v,4,\lambda)$
design $\DD=(P,\BB)$. Thus $|P|=v>4$, the blocks form a set
$\BB\subseteq\binom P4$, and each triple of points lies in exactly
$\lambda\ge1$ blocks. Blocks are not repeated. The complete system has
$\BB=\binom P4$ and $\lambda=v-3$. A group $G$ acts as a group of
automorphisms if it preserves $\BB$ setwise. In particular, $\BB$
may be a union of several $G$-orbits.

The present paper was prompted by a question of Luc Teirlinck.
He asked whether Theorem~1.1 of \cite{ZTZ} fully answered
Question~1.1 of that paper, as we claimed in its concluding section.
The question asks for all quadruple systems admitting an almost
simple group with socle $\PSL_n(q)$. The theorem treats the natural
projective action and assumes a single orbit on blocks. Teirlinck
also communicated to us a proof that, for $n\ge3$, the complete
system is the only simple quadruple system admitting $\PSL_n(q)$
in this action, even without block transitivity. We give his proof
in Section~\ref{sec:n3}.

The remaining case in the natural action is the projective line.
Already over $\FF_9$, a $\PGL_2(9)$-orbit of index one splits into
two $\PSL_2(9)$-orbits, neither of which is a design
(Section~\ref{sec:balance}). Thus even a list of all single orbits
that give designs would not suffice. We answer Question~1.1 for the
natural action by determining all invariant block sets for each
prescribed group. Our counts distinguish different block sets on the
fixed point set, even when the designs are isomorphic.

Other actions are the subject of \cite[Question~5.1]{ZTZ} and are
outside our classification. For instance, $\PSL_n(2)=\GL_n(2)$
also acts on all $2^n$ vectors, fixing zero. For $n\ge3$ the
affine planes in this action form a noncomplete Steiner quadruple
system, since three distinct vectors $a,b,c$ determine the fourth
vector $a+b+c$.

Let $q=p^e$ be a prime power and $P$ the point set of $\PG_{n-1}(q)$.
Throughout we take
\[
 n\ge2,\qquad v=|P|=\frac{q^n-1}{q-1}>4,\qquad
 \PSL_n(q)\le G\le\PGamL_n(q).
\]
In particular $q\ge4$ when $n=2$. We write
$\PSigL_2(q)=\PSL_2(q)\rtimes\operatorname{Gal}(\FF_q/\FF_p)$.
A triple is an unordered $3$-subset. A group transitive on triples
is called $3$-homogeneous. For a triple $T$ put
\[
 X_T(\BB)=\{x\in P\setminus T:T\cup\{x\}\in\BB\},\qquad
 \lambda_T(\BB)=|X_T(\BB)|.
\]
If $\BB$ is $G$-invariant, then $gX_T(\BB)=X_{gT}(\BB)$ for $g\in G$.
Thus it suffices to compare $\lambda_T$ on representatives of the
triple orbits.

The restriction to semilinear groups entails no loss for this
problem. When $n\ge3$ the proof uses only the subgroup $\PSL_n(q)$,
so it applies to any overgroup on $P$. For $n=2$ any group with
the given socle in the natural action normalizes $\PSL_2(q)$.
We verify in Section~\ref{sec:line} that the normalizer on the
projective line is $\PGamL_2(q)$.

\begin{theorem}\label{thm:main}
Let $\emptyset\ne\BB\subseteq\binom P4$ be $G$-invariant.
\begin{enumerate}
\item[\rm (i)] If $n\ge3$, then $(P,\BB)$ is a quadruple system if
and only if $\BB=\binom P4$.
\item[\rm (ii)] Suppose $n=2$. If $q$ is even, $q\equiv3\pmod4$,
or $G\not\le\PSigL_2(q)$, then $G$ is $3$-homogeneous and every
such $\BB$ gives a quadruple system.
\item[\rm (iii)] Suppose $n=2$, $q\equiv1\pmod4$ and
$G\le\PSigL_2(q)$. There are two triple orbits $\Delta_+$ and
$\Delta_-$. Let $n_\pm$ count the blocks in $\BB$ all four of whose
triples belong to $\Delta_\pm$, respectively. Then $(P,\BB)$ is a
quadruple system if and only if $n_+=n_-$.
\end{enumerate}
In each case the index of a system is $4|\BB|/\binom v3$.
\end{theorem}

The index formula follows by counting incident pairs of triples
and blocks. Part~(i) extends the single-orbit exclusion in
\cite[Proposition~3.2]{ZTZ} and the result for Steiner quadruple
systems in the natural action in \cite{Hub1}.

On the projective line, van Leijenhorst \cite{vL} studied the
$\PGL_2(q)$-orbits on four- and five-element sets. For $\PSL_2(q)$,
the distribution of designs among block orbits was studied by
Keranen and Kreher \cite{KK} for even $q$, by Cusack, Graham and
Kreher \cite{CGK} for $q\equiv3\pmod4$, and by Keranen, Kreher
and Shiue \cite{KKS} for $q\equiv1\pmod4$. For related results
on $3$-designs see \cite{Bal,CMOT,CMOT2,LW}.

We first determine which unions of orbits give designs
(Section~\ref{sec:line}). We then describe how the field and
projective parts of an element of $G$ act together on the orbits
(Section~\ref{sec:orbits}). This gives the enumerators
\eqref{eq:hompoly} and \eqref{eq:balancepoly}. For instance, for
$q\equiv1\pmod4$ the number of $\PSL_2(q)$-invariant systems is
\[
 2^{c-r}\binom{2r}{r}-1,\qquad
 c=\left\lceil\frac q6\right\rceil,\qquad
 r=\left\lfloor\frac{q-5}{24}\right\rfloor
\]
by Corollary~\ref{cor:closed}. Section~\ref{sec:final} gives the
flag-transitivity criterion and corrects the single-orbit
calculations in \cite{ZTZ}. Section~\ref{sec:tables} gives numerical
checks.

\section{The case \texorpdfstring{$n\ge3$}{n at least 3}}\label{sec:n3}

We give Teirlinck's proof of Theorem~\ref{thm:main}(i).
Temporarily allow the empty family, with index zero. The family
$\binom P4\setminus\BB$ is $G$-invariant and has index $v-3-\lambda$
whenever $\BB$ has index $\lambda$. It therefore suffices to show
that a system with $\lambda\le(v-3)/2$ is empty.

\begin{lemma}\label{lem:localize}
If $\lambda\le(v-3)/2$, every block containing a triple $T$ is
contained in its projective span $\langle T\rangle$.
\end{lemma}

\begin{proof}
Suppose $x\notin\langle T\rangle$ and choose a hyperplane $H$
containing $T$ but missing $x$. Take coordinates in which $H$ is
given by $t=0$. The transformations
\[
 (u,t)\longmapsto(u+ta,t),\qquad a\in\FF_q^{\,n-1},
\]
have determinant one, fix $H$ pointwise and act regularly on the
points $(u,1)$ outside $H$. If $T\cup\{x\}$ were a block, then
$T\cup\{y\}$ would be a block for every $y\notin H$. But
$|H|=(q^{n-1}-1)/(q-1)<q^{n-1}$, so
$\lambda\ge q^{n-1}>v/2$, a contradiction.
\end{proof}

\begin{proof}[Proof of Theorem~\ref{thm:main}\textup{(i)}]
Assume $0<\lambda\le(v-3)/2$. By Lemma~\ref{lem:localize}, a
collinear triple can only be completed on its line. Hence
$\lambda\le q-2$, which rules out $q=2$. Now choose a noncollinear triple $T$ and a block
$Q$ through $T$. The block lies in the plane $\pi=\langle T\rangle$.
No three of its points are collinear, since otherwise the entire
block would lie on their line. Thus $Q$ is a $4$-arc.

The setwise stabilizer of $\pi$ in $\PSL_n(q)$ induces a
group containing $\PSL_3(q)$ on $\pi$. Indeed, extend an element
of $\SL_3(q)$ acting on the underlying three-dimensional vector
space by the identity on a complement. In particular, all arcs in
the $\PSL_3(q)$-orbit of $Q$ are blocks.

The ordered $4$-arcs are projective frames, so $\PGL_3(q)$ is
transitive on $4$-arcs. Its normal subgroup $\PSL_3(q)$ has index
$\gcd(3,q-1)$, by the determinant modulo cubes. Thus the arcs
split into $k\le3$ orbits of equal length. Moreover $\PSL_3(q)$ is
transitive on ordered triangles, since one can rescale a vector
of a representing basis to adjust its determinant. Counting pairs
of an arc in one orbit and a triangle in that arc shows that each
orbit contributes the same number of arcs through $T$. The fourth
point can be any point off the three sides of $T$, giving
$q^2+q+1-3q=(q-1)^2$ choices in all. Consequently
\[
 \frac{(q-1)^2}{3}\le \frac{(q-1)^2}{k}\le\lambda\le q-2.
\]
This implies $q^2-5q+7\le0$, whereas
$q^2-5q+7=(q-5/2)^2+3/4>0$. The reduction by complementation
now proves the assertion.
\end{proof}

\section{Triples and quadruples on the projective line}\label{sec:line}

For the rest of the paper let
\[
 L=\PSL_2(q),\quad K=\PGL_2(q),\quad P=\FF_q\cup\{\infty\},
 \quad T_0=\{\infty,0,1\}.
\]
Put $\Om=\FF_q\setminus\{0,1\}$ and $B_x=T_0\cup\{x\}$ for $x\in\Om$.
For odd $q$ write $\chi$ for the quadratic character of $\FF_q$,
extended by $\chi(0)=0$. The determinant of a projectivity is
well defined modulo squares. In odd characteristic its character is
the sign of the projectivity in $K/L$.

\subsection{The normalizer and triple orbits}
We have $N_{\mathrm{Sym}(P)}(L)=\PGamL_2(q)$. Indeed,
$\PGamL_2(q)$ normalizes $L$. Conversely, since $K$ is sharply
$3$-transitive, after multiplication by an element of $K$ any
normalizing permutation $f$ fixes $\infty,0,1$ pointwise.
It normalizes the translations, the unique Sylow $p$-subgroup of
$L_\infty$, so $f(t+b)=f(t)+f(b)$ on $\FF_q$. It also normalizes
$L_{\infty,0}$, the group of square dilations. Evaluating at $1$
gives $f(at)=f(a)f(t)$ for each nonzero square $a$. Every field
element is a sum of two squares, allowing zero, since the set of
squares including zero has more than $q/2$ elements and thus meets
its image under $t\mapsto b-t$ for every $b$. Additivity now
gives multiplicativity for all $a$, so $f$ is a field automorphism.

The setwise stabilizer $H=K_{T_0}\cong S_3$
consists of the maps
\begin{equation}\label{eq:H}
 t\longmapsto t,\quad \frac1t,\quad 1-t,\quad
 \frac1{1-t},\quad\frac{t}{t-1},\quad\frac{t-1}{t}.
\end{equation}
Each involution in $H$ has determinant $-1$ modulo squares, and each
$3$-cycle has square determinant. Write $A=\langle t\mapsto
1/(1-t)\rangle$ for the subgroup of order three.

\begin{lemma}\label{lem:triples}
The group $G$ is $3$-homogeneous precisely in the cases of
Theorem~\ref{thm:main}\textup{(ii)}. For $q\equiv1\pmod4$, the
two $L$-orbits of triples have equal size and are given by
\[
 \Delta_\pm=\{hT_0:h\in K,\ \chi(\det h)=\pm1\}.
\]
Every field automorphism preserves both orbits.
\end{lemma}

\begin{proof}
For even $q$ we have $L=K$. For odd $q$, the number of $L$-orbits
on triples is $[K:LH]$. When $q\equiv3\pmod4$ we have $H\cap L=A$,
so $LH=K$. When $q\equiv1\pmod4$ we have $H\le L$, and the two
cosets of $L$ give the stated orbits. A field automorphism fixes
$T_0$ pointwise and preserves square classes. Thus $h\tau$ with
$h\in K$ and $\tau$ a field automorphism interchanges the two orbits
exactly when $\chi(\det h)=-1$.
\end{proof}

This proves Theorem~\ref{thm:main}(ii) by the invariance of
$\lambda_T$ on triple orbits.

\subsection{Cross-ratio classes and stabilizers}
For an ordered quadruple of distinct points, take the unique
projectivity mapping its first three entries to $\infty,0,1$,
in that order. We call the image $x$ of the fourth point the
cross-ratio and write $C=Hx$ for its \emph{class}. For $x\in\Om$ let
$V_x$ consist of the identity and the three projectivities below.
The second row gives their determinants modulo squares.
\[
\begin{array}{c|ccc}
 \text{map} & x/t &(t-x)/(t-1)& x(t-1)/(t-x)\\
 \hline
 \text{determinant}&-x&x-1&x(1-x)
\end{array}
\]
They induce the three double transpositions on $B_x$. Thus $V_x$
is a Klein four-group acting regularly on $B_x$.

\begin{lemma}\label{lem:class}
For $x\in\Om$ we have $K_{B_x}=V_x\rtimes H_x$, where
$H_x$ is the stabilizer of $x$ in $H$. The orbit $\mathcal O_C=K\cdot B_x$ satisfies
\[
 X_{T_0}(\mathcal O_C)=C,\qquad
 |\mathcal O_C|=\frac{|K|\,|C|}{24}.
\]
As $C$ runs over the classes, these are all the distinct $K$-orbits.
\end{lemma}

\begin{proof}
If $hB_x=B_y$ with $h\in K$, choose $u\in V_y$ taking $hx$ to $y$.
Then $uh$ stabilizes $T_0$ and takes $x$ to $y$. Conversely any
element of $H$ taking $x$ to $y$ takes $B_x$ to $B_y$. Every block
can be moved to some $B_x$ by sharp $3$-transitivity. Taking $y=x$
also proves the stabilizer factorization, since $V_x$ is normal in
$K_{B_x}$ by its action as the identity and the double transpositions.
Now $|K_{B_x}|=4|H_x|=24/|C|$.
\end{proof}

\begin{lemma}\label{lem:sizes}
All classes have size six, with the following exceptions.
\begin{enumerate}
\item[\rm (a)] For odd $q$ the class $\{-1,2,1/2\}$ has size
three, or size one in characteristic three.
\item[\rm (b)] If $3\mid q-1$, the two roots of $t^2-t+1=0$
form a class of size two.
\end{enumerate}
\end{lemma}

\begin{proof}
A point in a shorter class is fixed by an involution or a $3$-cycle
of $H$. The involutions fix no point of $\Om$ in characteristic
two. In odd characteristic their fixed points in $\Om$ are $-1$,
$1/2$ and $2$, which are in one class by \eqref{eq:H}. A $3$-cycle
fixes the roots of $t^2-t+1$. In characteristic three the only
root is $-1$. Otherwise the negatives of the roots are precisely
the nonidentity cube roots of unity, and inversion interchanges
the two roots when they exist.
\end{proof}

\subsection{The two triple orbits}
Suppose $q\equiv1\pmod4$. A block is \emph{pure of sign} $+$ or $-$
if all its triples belong to $\Delta_+$ or $\Delta_-$, respectively.
Call the remaining blocks \emph{mixed}. Put
\[
 \Lambda_1=\{x\in\Om:\chi(x)=\chi(x-1)=1\}.
\]

\begin{lemma}\label{lem:pure}
The block $B_x$ is pure of sign $+$ if $x\in\Lambda_1$.
Otherwise it contains two triples of each sign. Purity is constant on
$\mathcal O_C$, and $\Lambda_1$ is a union of classes of total size
$(q-5)/4$.
\end{lemma}

\begin{proof}
Since $V_x$ acts regularly on $B_x$, it takes $T_0$ to the four
triples of $B_x$. By Lemma~\ref{lem:triples} their signs are
\[
 1,\quad\chi(x),\quad\chi(x-1),\quad\chi(x)\chi(x-1),
\]
as $\chi(-1)=1$. These are either all positive or equally divided.
An element of $K$ preserves both signs or interchanges them, proving
the assertion about classes. Finally,
\[
 4|\Lambda_1|
 =\sum_{x\in\Om}(1+\chi(x))(1+\chi(x-1))
 =(q-2)-1-1-1=q-5.
\]
Indeed, each linear character sum over $\Om$ is $-1$, and
$\chi(x(x-1))=\chi((x-1)/x)$ there. The map $x\mapsto(x-1)/x$
permutes $\Om$.
\end{proof}

\begin{proof}[Proof of Theorem~\ref{thm:main}\textup{(iii)}]
Let $n_0$ count the mixed blocks and let $\lambda_\pm$ be the
values of $\lambda_T$ on $\Delta_\pm$. Counting incident pairs
of a block and one of its triples of a given sign gives
\[
 \lambda_+|\Delta_+|=4n_++2n_0,\qquad
 \lambda_-|\Delta_-|=4n_-+2n_0.
\]
As $|\Delta_+|=|\Delta_-|=\binom{q+1}3/2$, equality of the two
indices is equivalent to $n_+=n_-$.
\end{proof}

\section{The individual block orbits}\label{sec:orbits}

We now make Theorem~\ref{thm:main} constructive. Let $F$ be the
image of $G$ in $\operatorname{Gal}(\FF_q/\FF_p)$ and choose a
generator $\tau$ of $F$, possibly the identity. Field automorphisms
commute with $H$, so $F$ permutes the classes. For an $F$-orbit
$D$ on classes choose $C=Hx\in D$ and put
\[
 d=|D|,\qquad s=|C|,\qquad w_D=ds,\qquad
 \mathcal U_D=\bigcup_{C'\in D}\mathcal O_{C'}.
\]
In particular $d$ is the least positive integer $j$ with
$\tau^j(x)\in Hx$. By Lemma~\ref{lem:class},
$|\mathcal U_D|=|K|w_D/24$. The sets $\mathcal U_D$ partition
$\binom P4$ and are $G$-invariant.

For odd $q$, the map
\[
 h\rho\longmapsto\bigl(\chi(\det h),\rho\bigr),\qquad
 h\in K,\quad \rho\in\operatorname{Gal}(\FF_q/\FF_p),
\]
is a homomorphism with kernel $L$, since field automorphisms
preserve square classes. If $K\not\le G$, then $K\cap G=L$.
The image of $G$ therefore projects isomorphically onto $F$
and is the graph of a
homomorphism $F\to\{1,-1\}$. This gives two possibilities. Either
$G=L\rtimes F$, or $|F|$ is even and $G=\langle L,h\tau\rangle$
with $\chi(\det h)=-1$. The latter requires $q\equiv1\pmod4$,
since $e$ is then even. This describes the possible groups without
assuming that the field part of each element belongs to $G$.

\begin{lemma}\label{lem:split}
Suppose $q$ is odd. The orbit $\mathcal O_C$ splits into two
$L$-orbits if and only if
\begin{equation}\label{eq:split}
 \chi(-x)=\chi(x-1)=1 \quad\text{and}\quad H_x\le L.
\end{equation}
The two orbits then have equal size. For $q\equiv3\pmod4$ the
condition $H_x\le L$ is equivalent to $s$ being even. For
$q\equiv1\pmod4$ splitting occurs exactly for pure blocks, with
one orbit of each sign.
\end{lemma}

\begin{proof}
As $[K:L]=2$, splitting is equivalent to $K_{B_x}\le L$.
Use $K_{B_x}=V_x\rtimes H_x$ and the determinants of the three
double transpositions. When $q\equiv3\pmod4$, $H\cap L=A$, so
$H_x\le L$ precisely when $|H_x|=6/s$ is odd. When
$q\equiv1\pmod4$, $H\le L$ and the character condition is
$x\in\Lambda_1$. In this case $K\setminus L$ interchanges the
two signs.
\end{proof}

\begin{theorem}\label{thm:orbits}
For each $D$ the following rules give all the $G$-orbits in
$\mathcal U_D$.
\begin{enumerate}
\item[\rm (a)] If $K\le G$, there is one orbit.
\item[\rm (b)] If $K\not\le G$ and $q\equiv3\pmod4$, there are
two orbits when \eqref{eq:split} holds and one otherwise.
\item[\rm (c)] If $q\equiv1\pmod4$ and $G\le\PSigL_2(q)$, there
is one orbit for mixed blocks and two orbits, one of each sign,
for pure blocks.
\item[\rm (d)] If $K\not\le G$ and $G\not\le\PSigL_2(q)$, there
are two orbits when the blocks are pure and $d$ is even, and one
otherwise.
\end{enumerate}
In each two-orbit case the orbits have the same size. They may be
generated from $B_x$ and $aB_x$, respectively, for any
$a\in K\setminus L$. In the one-orbit cases $B_x$ suffices.
\end{theorem}

\begin{proof}
An element $h\rho\in G$ takes $\mathcal O_C$ to
$\mathcal O_{\rho C}$, since $\rho B_x=B_{\rho(x)}$ and
$h\in K$. Thus $G$ is transitive on the classes in $D$. If $K\le G$, or
if $\mathcal O_C$ is already a single $L$-orbit, this proves
transitivity on $\mathcal U_D$. Suppose now that $\mathcal O_C$
splits and $K\not\le G$. It suffices to decide whether the
stabilizer of $C$ in $G$ interchanges its two $L$-orbits.

In (b), $e$ is odd, so $G=L\rtimes F$. The stabilizer of $C$ acts
on the pair through a group of odd order, hence fixes both members.
In (c) all elements preserve signs. In (d) a lift $h\tau$ of
$\tau$ reverses signs. The stabilizer of $C$ is generated by $L$
and $(h\tau)^d$, and so interchanges the two members precisely
when $d$ is odd. In all cases where two orbits remain, each
contains one half of every $\mathcal O_{C'}$ with $C'\in D$.
\end{proof}

In the $3$-homogeneous cases let $b_D$ denote the number of
$G$-orbits in $\mathcal U_D$. Each has index $w_D/b_D$, by the
index formula in Theorem~\ref{thm:main} and
$|K|=6\binom{q+1}3$. Thus the polynomial
\begin{equation}\label{eq:hompoly}
 \prod_D \bigl(1+z^{w_D/b_D}\bigr)^{b_D}-1
\end{equation}
has coefficient at $z^\lambda$ equal to the number of systems
of index $\lambda$. There are $2^m-1$ systems in all, where
$m=\sum_D b_D$. In particular, for $G=K$ the possible single-orbit
indices are the class sizes. For $G\ge K$ a class must be taken
together with all its $F$-images, and the index can exceed six.
For example, the two size-six classes for $q=16$ are interchanged
by the Frobenius and together give index $12$ for $\PGamL_2(16)$.

\section{Enumeration with two triple orbits}\label{sec:balance}

Assume $q\equiv1\pmod4$ and $G\le\PSigL_2(q)$. Write $\mathcal M$
and $\mathcal P$ for the sets of $F$-orbits $D$ on mixed and pure
classes, respectively. For $D\in\mathcal P$ denote the two
$G$-orbits by $\mathcal U_D^+$ and $\mathcal U_D^-$. Each has
$|K|w_D/48$ blocks. With rows indexed by $\Delta_+,\Delta_-$,
the numbers of blocks through a fixed triple are
\begin{equation}\label{eq:cols}
\begin{array}{c|ccc}
 &\mathcal U_D\ (D\in\mathcal M)&
 \mathcal U_D^+\ (D\in\mathcal P)&\mathcal U_D^-\ (D\in\mathcal P)\\
 \hline
 \Delta_+ & w_D & w_D & 0\\
 \Delta_- & w_D & 0 & w_D
\end{array}
\end{equation}
by the incidence count in the proof of Theorem~\ref{thm:main}(iii).
For instance, for $q=9$ the class $\{-1\}$ is pure. Its two
$L$-orbits have columns $(1,0)$ and $(0,1)$, so their union
is a Steiner quadruple system.

\begin{corollary}\label{cor:count}
Choose $J\subseteq\mathcal M$ and $I_+,I_-\subseteq\mathcal P$,
not all empty. Their corresponding orbits in \eqref{eq:cols}
give a quadruple system precisely when
\[
 \sum_{D\in I_+} w_D=\sum_{D\in I_-}w_D=j
\]
for some $j$. Its index is $j+\sum_{D\in J}w_D$. Define $a_j$
by $\prod_{D\in\mathcal P}(1+z^{w_D})=\sum_{j\ge0}a_jz^j$.
The polynomial enumerating the systems by index is
\begin{equation}\label{eq:balancepoly}
 \prod_{D\in\mathcal M}(1+z^{w_D})\,
 \sum_{j\ge0}a_j^2z^j-1.
\end{equation}
Every attainable index is also attained by a system invariant under
$K\rtimes F$.
\end{corollary}

\begin{proof}
The two row sums in \eqref{eq:cols} must agree. At a common
pure contribution $j$ the two choices are independent, giving
$a_j^2$ possibilities. The subtraction removes the empty family.
Replacing $I_-$ by $I_+$ leaves the index unchanged and gives a
union of whole sets $\mathcal U_D$, as required.
\end{proof}

\begin{corollary}\label{cor:closed}
Let $G=L$ and $q\equiv1\pmod4$. Put $c=\lceil q/6\rceil$
and $r=\lfloor(q-5)/24\rfloor$. The number of systems is
\[
 2^{c-r}\binom{2r}{r}-1.
\]
A system invariant under $L$ but not under $K$ exists precisely
when $q\ge53$ in this congruence class.
\end{corollary}

\begin{proof}
Apply Corollary~\ref{cor:count} with $F=1$. Counting the classes in Lemma~\ref{lem:sizes}
gives $(q+5)/6$, $(q+3)/6$ or $(q+1)/6$ according as $q$ is
$1$, $3$ or $5$ modulo six. Thus there are $c$ classes.
The pure classes of size
less than six have sizes drawn without repetition from $\{2,3\}$
or, in characteristic three, from $\{1\}$. Their total size is
less than six and all their subset sums are distinct modulo six.
By Lemma~\ref{lem:pure}, $|\Lambda_1|=(q-5)/4$. Thus there are exactly $r$ pure classes
of size six. Reducing the balance equation modulo six forces the
same short pure classes to be selected on each side. Each such
class and each mixed class therefore gives one independent binary
choice. Among the $r$ remaining classes one must choose the same
number on both sides, in
$\sum_{i=0}^r\binom ri^2=\binom{2r}r$ ways. This proves the formula.
Every element of $K\setminus L$ interchanges the two halves of
each pure class. Thus $K$-invariance is equivalent to equality of
the selections. They can differ precisely when $r\ge2$, or
equivalently $q\ge53$.
\end{proof}

For $q=53$ the two pure classes are
\[
 C_1=H\cdot 7=\{7,10,16,38,44,47\},\qquad
 C_2=H\cdot 11=\{11,17,25,29,37,43\}.
\]
Take the positive half of $\mathcal O_{C_1}$ and the negative half
of $\mathcal O_{C_2}$.
Their union is a $3$-$(54,4,6)$ design. As neither half is a
design, this system cannot be expressed as a union of single
$L$-orbits that are themselves designs. In particular, the balance
condition need not hold separately within each class.

\section{Single orbits and flag transitivity}\label{sec:final}

A flag is a pair $(x,B)$ with $x\in B\in\BB$. For the prescribed
group $G$, flag transitivity is equivalent to transitivity on blocks
together with transitivity of $G_B$ on the points of one block $B$.
Both conditions refer to the same group.

\begin{proposition}\label{prop:flags}
Let $\BB$ be a single $G$-orbit in $\mathcal U_D$, with $s,d$ as
in Section~\ref{sec:orbits}. In the cases of
Theorem~\ref{thm:orbits} the following statements hold.
\begin{enumerate}
\item[\rm (a)] If $K\le G$, the system is flag-transitive.
\item[\rm (b)] If $K\not\le G$ and $q\equiv3\pmod4$, the system
is flag-transitive if and only if $s$ is odd or
\eqref{eq:split} holds.
\item[\rm (c)] If $q\equiv1\pmod4$ and $G\le\PSigL_2(q)$,
$\BB$ gives a design exactly when its blocks are mixed.
None of these designs is flag-transitive under $G$.
\item[\rm (d)] If $K\not\le G$ and $G\not\le\PSigL_2(q)$, the
system is flag-transitive if and only if the blocks are pure
or $d$ is odd.
\end{enumerate}
\end{proposition}

\begin{proof}
In (a) the subgroup $V_x$ is transitive on $B_x$, and the same
holds for every conjugate block. In all cases where
$\mathcal O_C$ splits, $K_{B_x}\le L$, so the same argument works
on both halves by normality of $L$ in $K$.

In (b) suppose that $\mathcal O_C$ does not split. If $s$ is
odd, $H_x$ contains an element outside $L$ fixing $x$. Thus
$L_{B_x}$ is transitive on $B_x$, since any element of $K_{B_x}$
taking $x$ to a given point can be adjusted on the right by this
element. If $s$ is even, then $H_x\le L$ and
$K_{B_x}\not\le L$. Hence the $L_{B_x}$-orbit of $x$ has length
$|K_{B_x}|/(2|H_x|)=2$. There are two orbits of length two,
since $L_{B_x}$ is normal in the transitive group $K_{B_x}$.
The quotient $G_{B_x}/L_{B_x}$ has odd order and cannot
interchange them.

In (c) the design assertion follows from \eqref{eq:cols}. In a
mixed block, deleting a point gives a triple of one of the two
signs. The two pairs of points so distinguished are preserved by
$G_B$. In (d) pure blocks have already been dealt with. For a
mixed block $B_x$, the group $V_x\cap L$ has order two and its
nonidentity element interchanges the two points in each pair.
Thus transitivity is equivalent to the presence in $G_{B_x}$ of
an element reversing signs. The field part $\tau^j$ of such an
element must stabilize $C$, so $d\mid j$, while sign reversal
requires $j$ odd. Thus $d$ must be odd. Conversely, for odd $d$,
$(h\tau)^d$ reverses signs and maps $B_x$ into $\mathcal O_C$.
Since $L$ is transitive on this mixed orbit, an element of $L$
can take the image back to $B_x$.
\end{proof}

\subsection{The role of the triple stabilizer}
If $G$ is $3$-homogeneous, $X_{T_0}(\BB)$ determines a
$G$-invariant family $\BB$, since every block has a translate
containing $T_0$. The possible sets $X_{T_0}(\BB)$ are precisely
the unions of the parts
\[
 X_{T_0}(\mathcal O),\qquad
 \mathcal O\text{ a }G\text{-orbit on }\binom P4.
\]
These form a partition of $\Om$. Each part is a union of
$G_{T_0}$-orbits. For $\mathcal O$ a single block orbit, the
$G_{T_0}$-orbits in its part correspond to the $G$-orbits on
flags of $\mathcal O$, by sending $(x,B)$ to $(B\setminus\{x\},x)$
and moving the first coordinate to $T_0$. Thus a part is one
$G_{T_0}$-orbit exactly in the flag-transitive case.

For instance, for $q=11$ and $G=L$, the class $H\cdot 3$ has size six
and $\chi(-3)=-1$. By Lemma~\ref{lem:split} it gives one block
orbit. Yet $G_{T_0}=A$ has two orbits $\{3,5,8\}$ and $\{4,7,9\}$
in $H\cdot 3$. Selecting just one of them and taking the $G$-orbit
of the corresponding blocks recovers the full orbit of index six.

\subsection{Corrections to the single-orbit results}\label{sec:corrections}
For the natural projective action, Theorem~\ref{thm:orbits} and
Proposition~\ref{prop:flags} give the following replacement for
the projective-line cases of Theorems~1.1 and~1.2 of \cite{ZTZ}.
Each row refers to one $F$-orbit $D$ on classes. The first column
uses the cases of Theorem~\ref{thm:orbits}. The number $b_D$ counts
all block orbits in $\mathcal U_D$, and the last two columns apply
to each of these orbits separately. A dash indicates that a
single orbit does not give a design.
\[
\begin{array}{clccc}
\hline
 \text{Case} & \text{Condition} & b_D & \lambda &
     \text{Flag-transitive under }G\\
\hline
 \text{(a)} & \text{all classes} & 1 & sd & \text{yes}\\
 \text{(b)} & \eqref{eq:split}\ \text{holds} & 2 & sd/2 & \text{yes}\\
            & \eqref{eq:split}\ \text{fails} & 1 & sd & s\ \text{odd}\\
 \text{(c)} & \text{mixed} & 1 & sd & \text{no}\\
            & \text{pure} & 2 & \text{--} & \text{--}\\
 \text{(d)} & \text{mixed} & 1 & sd & d\ \text{odd}\\
            & \text{pure},\ d\ \text{odd} & 1 & sd & \text{yes}\\
            & \text{pure},\ d\ \text{even} & 2 & sd/2 & \text{yes}\\
\hline
\end{array}
\]
Here are four corrections in the natural action.

\smallskip
\noindent\textit{The length of a field orbit.}
In \cite[Proposition~3.3(I)(ii)]{ZTZ} the return test must include
$\tau^j(x)=x$. For $q=64$ take $\tau(t)=t^8$,
$G=K\rtimes\langle\tau\rangle$ and
$x\in\FF_8\setminus\{0,1\}$. Since $x$ has degree three over
$\FF_2$, its class has size six. Thus none
of the five nonidentity maps in \eqref{eq:H} fixes $x$. But
$\tau(x)=x$ and $d=1$, giving index six even though $|\tau|=2$.

In odd characteristic the signs in \eqref{eq:H} matter in the
return tests of \cite[Propositions~3.5(iv) and~3.7(v)]{ZTZ}.
For example, let $\FF_{25}=\FF_5(u)$ with $u^2=2$, let
$x=3+u$ and take $G=\PGamL_2(25)$. Then $x^5=1-x$ and
$x^2-x+2=0$. Thus $s=6$ and $d=1$. The six expressions in
\cite[Proposition~3.5(iv)]{ZTZ}, evaluated at $x$, give
$3+u,4+2u,4+u,4u,1+u,2u$. They miss $1-x=3-u$ and would
give index twelve in place of six.

\par\penalty-250\smallskip
\noindent\textit{The square test for $q\equiv1\pmod4$.}
The last case of the proof of \cite[Proposition~3.8]{ZTZ}
misses one possibility. For $q=13$ and $x=6$, both $6$ and $5$
are nonsquares, yet the signs are $+,-,-,+$.
The class has size six and gives one $L$-orbit of index six.
In the same class, $1/6=11$ is a nonsquare while $10$ is a
square. Thus this error affects the test on representatives.
The orbit itself can be obtained from the representative $11$.

\smallskip
\noindent\textit{A flag-transitive orbit of index nine.}
The restriction $q\equiv3\pmod{12}$ in the size-three case of
\cite[Proposition~3.6(i)]{ZTZ} and in
\cite[Proposition~3.7(iv)]{ZTZ} misses split classes of size six.
Take $q=7^3=343\equiv7\pmod{12}$, $G=\PSigL_2(q)$,
$\FF_q=\FF_7(u)$ with $u^3=2$, and $x=1+u$. The polynomial
$t^3-2$ is irreducible over $\FF_7$. The norms of $-x$ and $x-1$
to $\FF_7$ are $-3=4$ and $2$, respectively, both squares.
Since $\chi_{343}(a)=\chi_7(N_{\FF_q/\FF_7}(a))$ for
$a\in\FF_q^\times$, the two character conditions in
\eqref{eq:split} hold. Also $s=6$ by Lemma~\ref{lem:sizes}
since $x$ has degree three, so $H_x=1$.
Moreover $x^7=1+4u$ is neither $x$ nor $1-x$. Equality with any
of the other four expressions in \eqref{eq:H} would give a
nonzero polynomial of degree at most two in $u$. Hence $d=3$.
The two $G$-orbits each give a flag-transitive $3$-$(344,4,9)$
design. For this $q$, cases (1) and (2) of
\cite[Theorem~1.1(III)(i)]{ZTZ} give indices one and three,
case (3) requires $q\equiv3\pmod{12}$, and case (4) gives a
multiple of six. Thus index nine is missing there and in
\cite[Theorem~1.2(II)(i)]{ZTZ}.

\smallskip
\noindent\textit{A block-transitive orbit of index twelve.}
Return to $\FF_{25}=\FF_5(u)$, $u^2=2$, and take
\[
 \tau(t)=t^5,\qquad h(t)=ut,\qquad G=G_*=\langle L,h\tau\rangle.
\]
The norms of $u$ and $u-1$ are $-2$ and $-1$, so $u$ is a
nonsquare and $u-1$ is a square. Thus $G$ is as in
Theorem~\ref{thm:orbits}(d) and $B_u$ is mixed. Directly,
\[
 Hu=\{u,3u,1-u,-1-u,2+u,1+2u\},\qquad u^5=-u\notin Hu.
\]
Hence $s=6$ and $d=2$. The orbit $G\cdot B_u$ consists of two
$K$-orbits and gives a $3$-$(26,4,12)$ design. Since $(h\tau)^2$ is multiplication by the square $u^6$, we
have $|G|=2|L|=15600$. The orbit has $7800$ blocks, so
$|G_{B_u}|=2$ and $G$ cannot be flag-transitive.
Here $\tau^2=1$, and the two cosets used in
\cite[Proposition~3.10(II)]{ZTZ} already exhaust $G$. The index
therefore exceeds the bound of six in that calculation and in
\cite[Proposition~3.11(ii)]{ZTZ} for this case. Consequently
\cite[Theorem~1.1(IV)]{ZTZ} misses this orbit, and the assertion
of flag transitivity for this type of group in
\cite[Section~4.2, Case~(I)(v)]{ZTZ} requires the qualification
in Proposition~\ref{prop:flags}(d).
The larger group $\PGamL_2(25)$ \emph{is} flag-transitive on the
same system, by Proposition~\ref{prop:flags}(a).

\section{Numerical checks}\label{sec:tables}

We checked the counts in \eqref{eq:hompoly} and
\eqref{eq:balancepoly} by independently generating permutation
orbits on triples and $4$-subsets. For each triple representative
$T$ and block orbit $\mathcal O$ we computed the entry
$|\{B\in\mathcal O:T\subset B\}|$. Starting with the zero vector,
we included or omitted each column in turn, retaining the
multiplicity of each sum. The positive constant vectors give
exactly the systems counted in Tables~\ref{tab:main}
and~\ref{tab:balance}. Thus the counts include the complete
system. In both tables $m$ denotes the number of block orbits.
For the examples in Section~\ref{sec:corrections} we also checked
the stabilizers directly. For each allowed field automorphism and
each of the $24$ permutations of the four points, the first three
images determine the projectivity. We tested the fourth image and
the determinant condition for membership in $G$.

On the line we used translations by the elements of an
$\FF_p$-basis and $t\mapsto-1/t$ to generate $L$. We adjoined
a nonsquare dilation for $K$ in odd characteristic, the Frobenius
for $\PSigL_2(q)$, or $t\mapsto ut^5$ for the group $G_*$ of
the preceding example over $\FF_{25}$. In Table~\ref{tab:main}
we write $S=\PSigL_2(q)$ and use the sets
\[
 \begin{aligned}
 I_{25}&=\{2,3,5,6,8,9,11,12,14,15,17,18,20,21,23\},\\
 I_{27}&=\{i:1\le i\le25,\ i\not\equiv2\pmod3\}.
 \end{aligned}
\]

\begin{table}[htbp]
\centering
\caption{Invariant systems on the projective line for selected groups.}
\label{tab:main}
\setlength{\tabcolsep}{10pt}
\renewcommand{\arraystretch}{1.08}
\begin{tabular}{@{}rccrl@{}}
\hline
$q$ & $G$ & $m$ & Systems & Indices $\lambda$\\
\hline
$4$ & $L$ & $1$ & $1$ & $2$\\
$5$ & $L$ & $1$ & $1$ & $3$\\
$7$ & $L$ & $3$ & $7$ & $1,2,3,4,5$\\
$7$ & $K$ & $2$ & $3$ & $2,3,5$\\
$8$ & $L$ & $1$ & $1$ & $6$\\
$9$ & $L$ & $3$ & $3$ & $1,6,7$\\
$9$ & $K$ & $2$ & $3$ & $1,6,7$\\
$11$ & $L$ & $2$ & $3$ & $3,6,9$\\
$13$ & $L$ & $4$ & $7$ & $2,3,5,6,8,9,11$\\
$13$ & $K$ & $3$ & $7$ & $2,3,5,6,8,9,11$\\
$16$ & $L$ & $3$ & $7$ & $2,6,8,12,14$\\
$16$ & $S$ & $2$ & $3$ & $2,12,14$\\
$17$ & $L$ & $4$ & $7$ & $3,6,9,12,15$\\
$19$ & $L$ & $5$ & $31$ & $1,2,\ldots,17$\\
$23$ & $L$ & $5$ & $31$ & $3,6,\ldots,21$\\
$25$ & $L$ & $7$ & $31$ & $I_{25}$\\
$25$ & $S$ & $6$ & $15$ & $I_{25}$\\
$25$ & $G_*$ & $4$ & $15$ & $I_{25}$\\
$27$ & $L$ & $6$ & $63$ & $I_{27}$\\
$29$ & $L$ & $6$ & $31$ & $3,6,\ldots,27$\\
$31$ & $L$ & $8$ & $255$ & $1,2,\ldots,29$\\
\hline
\end{tabular}
\end{table}

\begin{table}[htbp]
\centering
\caption{Counts for $q\equiv1\pmod4$, with $m$ the number of $L$-orbits.}
\label{tab:balance}
\setlength{\tabcolsep}{10pt}
\renewcommand{\arraystretch}{1.1}
\begin{tabular}{@{}rccrr@{}}
\hline
$q$ & Pure class sizes & $m$ & $L$-invariant & $K$-invariant\\
\hline
$37$ & $2,6$ & $9$ & $127$ & $127$\\
$41$ & $3,6$ & $9$ & $127$ & $127$\\
$49$ & $2,3,6$ & $12$ & $511$ & $511$\\
$53$ & $6,6$ & $11$ & $767$ & $511$\\
$61$ & $2,6,6$ & $14$ & $3071$ & $2047$\\
\hline
\end{tabular}
\end{table}

For $n\ge3$ we used elementary matrices acting on projective
points. In each case below the only positive constant sum was
obtained by taking every column.
\[
\begin{array}{c|rrrrrrr}
(n,q)&(3,2)&(3,3)&(3,4)&(3,5)&(4,2)&(4,3)&(5,2)\\
\hline
\lambda&4&10&18&28&12&37&28
\end{array}
\]

\section*{Acknowledgements}
We thank Luc Teirlinck for asking whether our earlier work fully
answered Question~1.1 of \cite{ZTZ} and for communicating to us
his proof of Theorem~\ref{thm:main}(i) for $n\ge3$.

\section*{Funding}
This work was supported by the National Natural Science Foundation
of China (grant number 12001204).

\section*{Data and code availability}
The Python program \texttt{verify.py} reproduces the numerical
checks in Section~\ref{sec:tables} using only the standard library.
The accompanying files give the orbit incidence columns, the
counts by index and the block stabilizer computations.

\section*{Declaration of generative AI use}
In preparing this manuscript, I used OpenAI Codex to assist with checking the proof and references and with revising the exposition.


\begin{thebibliography}{99}

\bibitem{Bal} N.~Balachandran, D.~Ray-Chaudhuri, Simple $3$-designs and $\PSL(2,q)$ with
$q\equiv1\pmod4$, Des. Codes Cryptogr. \textbf{44} (2007) 263--274.
\doi{10.1007/s10623-007-9096-z}

\bibitem{CMOT} P.~J. Cameron, H.~R. Maimani, G.~R. Omidi, B.~Tayfeh-Rezaie, $3$-Designs from
$\PSL(2,q)$, Discrete Math. \textbf{306} (2006) 3063--3073.
\doi{10.1016/j.disc.2005.06.041}

\bibitem{CMOT2} P.~J. Cameron, G.~R. Omidi, B.~Tayfeh-Rezaie, $3$-Designs from $\PGL(2,q)$,
Electron. J. Combin. \textbf{13} (2006) \#R50.
\doi{10.37236/1076}

\bibitem{CGK} C.~A. Cusack, S.~W. Graham, D.~L. Kreher, Large sets of $3$-designs from
$\PSL(2,q)$, with block sizes $4$ and $5$, J. Combin. Des. \textbf{3} (1995) 147--160.
\doi{10.1002/jcd.3180030207}

\bibitem{Hub1} M.~Huber, Almost simple groups with socle $L_n(q)$ acting on Steiner quadruple
systems, J. Combin. Theory Ser. A \textbf{117} (2010) 1004--1007.
\doi{10.1016/j.jcta.2009.06.004}

\bibitem{KK} M.~S. Keranen, D.~L. Kreher, $3$-Designs of $\PSL(2,2^n)$ with block sizes $4$ and
$5$, J. Combin. Des. \textbf{12} (2004) 103--111.
\doi{10.1002/jcd.10068}

\bibitem{KKS} M.~S. Keranen, D.~L. Kreher, P.~J.-S. Shiue, Quadruple systems of the projective
special linear group $\PSL(2,q)$, $q\equiv1\pmod4$, J. Combin. Des. \textbf{11} (2003) 339--351.
\doi{10.1002/jcd.10043}

\bibitem{vL} D.~C. van Leijenhorst, Orbits on the projective line, J. Combin. Theory Ser. A
\textbf{31} (1981) 146--154.
\doi{10.1016/0097-3165(81)90011-X}

\bibitem{LW} W.~Liu, J.~Tang, Y.~Wu, Some new $3$-designs from $\PSL(2,q)$ with $q\equiv1\pmod4$,
Sci. China Math. \textbf{55} (2012) 1901--1911.
\doi{10.1007/s11425-012-4454-3}

\bibitem{ZTZ} Z.~Zhang, D.~Tian, S.~Zhou, On quadruple systems with index $\lambda$, J. Combin.
Theory Ser. A \textbf{222} (2026) 106177.
\doi{10.1016/j.jcta.2026.106177}

\end{thebibliography}
\end{document}